\documentclass[a4paper]{amsart}
\usepackage{amsmath, amsthm, amsfonts, mathtools, tikz-cd, amssymb}
\usepackage{enumitem}
\usepackage{hyperref}

\title[Improving finiteness properties via factorisation]{Improving finiteness properties via factorisation}
\date{\today}


\author[K.~Li]{Kevin Li}
\address{Fakultät f\"ur Mathematik, Karlsruher Institut f\"ur Technologie, 76131 Karlsruhe, Germany}
\email{kevin.li@kit.edu}

\author[L.J.~S\'anchez Salda\~na]{Luis Jorge S\'anchez Salda\~na}
\address{Departamento de Matem\'aticas, Facultad de Ciencias, Universidad Nacional Aut\'onoma de M\'exico, 04510 Ciudad de M\'exico, Mexico}
\email{luisjorge@ciencias.unam.mx}

\theoremstyle{definition}
\newtheorem{defn}{Definition}[section]
\newtheorem{ex}[defn]{Example}
\newtheorem{rem}[defn]{Remark}
\newtheorem*{ackn}{Acknowledgements}
\newtheorem*{decl}{Declaration}
\theoremstyle{plain}
\newtheorem{lem}[defn]{Lemma}
\newtheorem{thm}[defn]{Theorem}
\newtheorem{cor}[defn]{Corollary}

\numberwithin{equation}{section}

\newcommand{\enum}{\rm{(\roman*)}}

\newcommand{\IN}{\ensuremath{\mathbb{N}}}
\newcommand{\IZ}{\ensuremath{\mathbb{Z}}}

\newcommand{\sfF}{\ensuremath{\mathsf{F}}}
\newcommand{\sfFP}{\ensuremath{\mathsf{FP}}}

\DeclareMathOperator{\ind}{ind}
\DeclareMathOperator{\res}{res}

\begin{document}

\begin{abstract}
	Let~$G$ be a group acting cocompactly on a contractible CW-complex~$X$.
	A classical combination theorem for finiteness properties deduces that~$G$ is of type~$\sfF_n$ if for all~$i\in \IN$, the stabilisers of $i$-cells of~$X$ are of type~$\sfF_{n-i}$.
	We improve this theorem by relaxing the condition on vertex stabilisers from being of type~$\sfF_n$ to being of type~$\sfF_{n-1}$ and requiring the inclusion into~$G$ to factor through a group of type~$\sfF_n$.
	We discuss examples where our theorem applies but the classical one does not.
\end{abstract}

\maketitle

\section{Introduction}

Finiteness properties of groups generalise finite generation and finite presentability.
This note is concerned with combination theorems that allow to deduce finiteness properties of new groups from old ones.
All groups will be discrete.

Let~$n\in \IN$.
A group~$G$ is \emph{of type~$\sfF_n$} if there exists a CW-model for~$BG$ with finite $n$-skeleton or, equivalently, if there exists a $G$-CW-model for~$EG$ with cocompact $n$-skeleton.
Every group is of type~$\sfF_0$ and a group is of type~$\sfF_1$ (resp.\ of type~$\sfF_2$) if and only if it is finitely generated (resp.\ finitely presented).
We recall two results for finiteness properties of group extensions and amalgamated products.

\begin{cor}
\label{cor:extension_classical}
	Let~$n\in \IN_{\ge 1}$.
	Let~$1\to N\to G\to Q\to 1$ be a group extension.
	If~$Q$ and~$N$ are of type~$\sfF_n$, then~$G$ is of type~$\sfF_n$.
\end{cor}

\begin{cor}
\label{cor:amalgam_classical}
	Let~$n\in \IN_{\ge 1}$.
	Let~$G=G_1\ast_{G_0} G_2$ be an amalgamated product.
	If~$G_0$ is of type~$\sfF_{n-1}$ and~$G_1$ and~$G_2$ are of type~$\sfF_n$, then~$G$ is of type~$\sfF_n$.
\end{cor}

Both Corollary~\ref{cor:extension_classical} and Corollary~\ref{cor:amalgam_classical} are consequences of the following classical combination theorem.

\begin{thm}[{\cite{Brown87}, \cite[Theorem~7.3.1]{Geoghegan08}}]
\label{thm:combination_classical}
	Let~$n\in \IN_{\ge 1}$.
	Let~$G$ be a group and let~$X$ be a $G$-CW-complex.
	Suppose that the following hold:
	\begin{enumerate}[label=\enum]
		\item $X$ is $(n-1)$-connected;
		\item The $n$-skeleton~$X^{(n)}$ is cocompact;
		\item For every~$i\in \{0,\ldots,n-1\}$, all stabilisers of $i$-cells of~$X$ are of type~$\sfF_{n-i}$.
	\end{enumerate}
	Then~$G$ is of type~$\sfF_n$.
\end{thm}

Our main result is the following improvement of Theorem~\ref{thm:combination_classical}, where the condition on vertex stabilisers is relaxed.
We say that a group homomorphism $\alpha\colon H\to G$ \emph{factors through a group~$K$} if there exist group homomorphisms~$\beta\colon H\to K$ and $\varphi\colon K\to G$ such that~$\alpha=\varphi\circ \beta$.
Note that if~$\alpha$ is injective, also~$\beta$ is injective but~$\varphi$ need not be injective.

\begin{thm}
\label{thm:combination}
	Let~$n\in \IN_{\ge 1}$.
	Let~$G$ be a group and let~$X$ be a $G$-CW-complex.
	Suppose that the following hold:
	\begin{enumerate}[label=\enum]
		\item $X$ is $(n-1)$-connected;
		\item The $n$-skeleton~$X^{(n)}$ is cocompact;
		\item For every~$i\in \{1,\ldots,n-1\}$, all stabilisers of $i$-cells of~$X$ are of type~$\sfF_{n-i}$;
		\item For every $0$-cell~$v$ of~$X$, the stabiliser~$G_v$ is of type~$\sfF_{n-1}$ and the inclusion~$G_v\to G$ factors through a group~$K_v$ of type~$\sfF_{n}$.
	\end{enumerate}
	Then~$G$ is of type~$\sfF_n$.
\end{thm}

We obtain the following consequences for group extensions and amalgamated products, improving Corollary~\ref{cor:extension_classical} and Corollary~\ref{cor:amalgam_classical}.

\begin{cor}
\label{cor:extension}
	Let~$n\in \IN_{\ge 1}$.
	Let~$1\to N\to G\to Q\to 1$ be a group extension.
	 If~$Q$ is of type~$\sfF_n$, $N$ is of type~$\sfF_{n-1}$, and the inclusion~$N\to G$ factors through a group~$K$ of type~$\sfF_n$, then~$G$ is of type~$\sfF_n$.
\end{cor}

Corollary~\ref{cor:extension} is a generalisation of a result by Kuckuck~\cite[Proposition~4.3]{Kuckuck14}, where~$N$ is required to be normal in~$K$, which was our main inspiration.
Kuckuck's result (Corollary~\ref{cor:two_extensions}) has found many applications, e.g., to subdirect products~\cite{Kuckuck14,Kochloukova-Lima18,Cohen-Shusterman} and algebraic fibring~\cite{Kochloukova-Vidussi23}, and we expect that so will Theorem~\ref{thm:combination}.

\begin{cor}
\label{cor:amalgam}
	Let~$n\in \IN_{\ge 1}$.
	Let~$G=G_1\ast_{G_0} G_2$ be an amalgamated product.
	If~$G_0,G_1,G_2$ are of type~$\sfF_{n-1}$ and for~$j\in \{1,2\}$, the inclusion~$G_j\to G$ factors through a group~$K_j$ of type~$\sfF_n$, then~$G$ is of type~$\sfF_n$.
\end{cor}

In Section~\ref{sec:examples}, we give examples where  Corollary~\ref{cor:extension} and Corollary~\ref{cor:amalgam} apply but the classical Corollary~\ref{cor:extension_classical} and Corollary~\ref{cor:amalgam_classical} do not (Example~\ref{ex:extension} and Example~\ref{ex:amalgam}).
We also note that the condition on stabilisers of positive-dimensional cells cannot be relaxed in a similar way to the condition on vertex stabilisers (Example~\ref{ex:edges}).

\begin{rem}
	We consider only geometric finiteness properties, but the analogous results for algebraic finiteness properties also hold.
	Let~$n\in \IN$ and let~$R$ be a ring.
	A group~$G$ is \emph{of type~$\sfFP_n(R)$} if the trivial $RG$-module~$R$ admits a projective $RG$-resolution that is finitely generated in degrees~$\le n$.
	The algebraic version of the classical Theorem~\ref{thm:combination_classical} for type~$\sfFP_n(R)$ is found in~\cite[Proposition~1.1]{Brown87}.
	One can prove an algebraic version of our Theorem~\ref{thm:combination} for type~$\sfFP_n(R)$ by closely mimicking the topological proof of Theorem~\ref{thm:combination} algebraically on the level of chain complexes (using~\cite[Proposition~2.4]{LLMSU} instead of Theorem~\ref{thm:blow-up}).
	The algebraic version of Corollary~\ref{cor:extension} for type~$\sfFP_n(R)$ is a generalisation of a result by Kochloukova--Lima~\cite[Theorem~A]{Kochloukova-Lima18}, where~$N$ is required to be normal in~$K$, which was proved using sophisticated spectral sequence arguments.
	We find the proof on the level of chain complexes, which is left implicit, easier.
\end{rem}

\begin{ackn}
	The first author was supported by the Deutsche Forschungsgemeinschaft (DFG), project no.~570747020.
    The second author is grateful for the financial support of the DGAPA-UNAM grant PAPIIT~IN102426.
\end{ackn}

\begin{decl}
	We have not used any LLM tools in the research for nor the writing of this article.
\end{decl}

\section{Improving cocompactness of classifying spaces}

We recall the induction of equivariant CW-complexes.
Let~$\alpha\colon H\to G$ be a group homomorphism and let~$Y$ be an $H$-CW-complex.
The \emph{induction~$\ind_\alpha Y$ of~$Y$ along~$\alpha$} is the $G$-CW-complex given by
\[
	\ind_\alpha Y\coloneqq (G\times Y)/\sim,
\]
where~$(g,hy)\sim (g\alpha(h),y)$ and with $G$-action~$g'[g,y]=[g'g,y]$ for~$g,g'\in G$, $h\in H$, $y\in Y$.
There is an $\alpha$-equivariant map 
\[
	Y\to \ind_\alpha Y, \quad y\mapsto [e_G,y],
\]
where~$e_G\in G$ is the neutral element.
If the $H$-CW-complex~$Y$ is free (resp.\ has cocompact $n$-skeleton), then the $G$-CW-complex~$\ind_\alpha Y$ is free (resp.\ has cocompact $n$-skeleton).

If~$\alpha\colon H\to G$ factors through a group~$K$ as the composition~$\varphi\circ \beta$, then there is an isomorphism of $G$-CW-complexes
\[
	\ind_\alpha Y\cong \ind_\varphi \ind_\beta Y.
\]

\begin{lem}
\label{lem:cylinder}
	Let~$n\in \IN_{\ge 1}$. 
	Let~$\beta\colon H\to K$ be a group homomorphism, where~$H$ is of type~$\sfF_{n-1}$ and~$K$ is of type~$\sfF_n$.
	Let~$Y$ be an $H$-CW-model for~$EH$ with cocompact $(n-1)$-skeleton.
	Then there exists a $K$-CW-model~$\overline{Y}$ for~$EK$ with cocompact $n$-skeleton that contains~$\ind_\beta Y^{(n-1)}$ as a $K$-subcomplex.
	\begin{proof}
		Let~$Z$ be a $K$-CW-model for~$EK$ with cocompact $(n-1)$-skeleton.
		Since the $K$-CW-complex~$\ind_\beta Y$ is free, there exists a $K$-map~$\ind_\beta Y\to Z$ which is unique up to $K$-homotopy.
		By replacing~$Z$ with the mapping cylinder of the $K$-map $\ind_\beta Y\to Z$, we may assume that~$Z$ contains~$\ind_\beta Y$ as a $K$-subcomplex.
		The $(n-1)$-skeleton~$Z^{(n-1)}$ is a free, cocompact, $(n-1)$-dimensional, $(n-2)$-connected $K$-CW-complex containing~$\ind_\beta Y^{(n-1)}$.
		Since~$K$ is of type~$\sfF_n$, we can attach finitely many free $K$-orbits of $n$-cells to~$Z^{(n-1)}$ to obtain an~$(n-1)$-connected space~\cite[Theorem~8.2.1]{Geoghegan08}.
		By further attaching (possibly infinitely many) free $K$-orbits of cells of dimension~$\ge n+1$, we obtain a model~$\overline{Y}$ for~$EK$ as desired. 
	\end{proof}
\end{lem}

We recall a well-known ``blow-up" construction.

\begin{thm}[\cite{Haefliger92}]
\label{thm:blow-up}
	Let~$G$ be a group and let~$X$ be a $G$-CW-complex.
	For every~$i\in \IN$, let~$\Sigma_i$ be a set of $G$-orbit representatives of all $i$-cells of~$X$.
	For every~$\sigma\in \Sigma_i$, we fix a model for~$E(G_\sigma)$ and denote by~$\alpha_\sigma\colon G_\sigma\to G$ the inclusion.
	Then there exists a free $G$-CW-complex~$W$ and a $G$-map $p\colon W\to X$ satisfying the following:
	\begin{enumerate}[label=\enum]
		\item The $G$-space~$W$ admits a $G$-invariant filtration~$(W_i)_{i\in \IN}$ such that there exist $G$-pushouts
		\[\begin{tikzcd}
			\coprod_{\sigma\in \Sigma_i} \ind_{\alpha_\sigma} E(G_\sigma)\times S^{i-1}\ar{r}\ar[hook]{d}
			& W_{i-1}\ar{d}
			\\
			\coprod_{\sigma\in \Sigma_i} \ind_{\alpha_\sigma} E(G_\sigma)\times D^i\ar{r}
			& W_i
		\end{tikzcd}\]
		\item The $G$-map~$p\colon W\to X$ is a (non-equivariant) homotopy equivalence.
	\end{enumerate}
\end{thm}

Theorem~\ref{thm:combination_classical} is a direct consequence of Theorem~\ref{thm:blow-up}.
The key idea for improving Theorem~\ref{thm:combination_classical} is as follows.
In the situation of Theorem~\ref{thm:combination}, choose models for the~$(E(G_\sigma))_\sigma$ witnessing the given finiteness properties.
Then the blow-up~$W$ of~$X$ is a model for~$EG$ with cocompact $(n-1)$-skeleton and $n$-cells of two kinds: finitely many $G$-orbits of $n$-cells outside of~$\coprod_{v\in \Sigma_0} \ind_{\alpha_v} E(G_v)\times D^0$ and possibly infinitely many $G$-orbits of $n$-cells in~$\coprod_{v\in \Sigma_0} \ind_{\alpha_v} E(G_v)\times D^0$.
Let~$V$ be the $G$-subcomplex of~$W^{(n)}$ consisting of~$W^{(n-1)}$ and all $n$-cells of the first kind.
Then~$V$ is cocompact but not necessarily $(n-1)$-connected.
We want to make~$V$ $(n-1)$-connected by attaching only finitely many $G$-orbits of $n$-cells.
For all~$v\in \Sigma_0$, if the inclusion~$\alpha_v\colon G_v\to G$ factors through a group~$K_v$ of type~$\sfF_n$ as the composition~$\varphi_v\circ \beta_v$, then this can be achieved by attaching to~$V$ the $n$-cells of~$\ind_{\varphi_v} E(K_v)$, where~$E(K_v)$ is a model with cocompact $n$-skeleton containing~$\ind_{\beta_v} E(G_v)^{(n-1)}$.

We formulate the procedure of deleting and attaching cells to restore higher connectivity as the general Lemma~\ref{lem:surgery}.
This strategy was used by Kuckuck~\cite[Theorem~4.5]{Kuckuck14} on the (non-equivariant) level of orbit spaces in the special case of group extensions.

\begin{lem}
\label{lem:surgery}
	Let~$n\in \IN_{\ge 1}$.
	Let~$\alpha\colon H\to G$ be an injective group homomorphism that factors through a group~$K$ as the composition~$\varphi\circ \beta$.
	Let~$W$ be an $(n-1)$-connected $G$-CW-complex.
	Let~$Y$ be a free $H$-CW-complex such that~$\ind_\alpha Y$ is a $G$-subcomplex of~$W$.
	Let~$V$ be the $G$-subcomplex of~$W$ consisting of~$W^{(n-1)}$ and all $n$-cells of~$W$ that do not lie in~$\ind_\alpha Y$.
	Suppose that there exists an $(n-1)$-connected free $K$-CW-complex~$\overline{Y}$ containing~$\ind_\beta Y^{(n-1)}$ as a $K$-subcomplex.
	Then there exists a $G$-map~$f\colon \ind_\varphi \overline{Y}^{(n-1)}\to V$ such that the $G$-CW-complex~$\overline{W}$ obtained as the $G$-pushout
	\[\begin{tikzcd}
		\ind_\varphi \overline{Y}^{(n-1)}\ar[hook]{r}\ar{d}{f}
		& \ind_\varphi \overline{Y}\ar{d}
		\\
		V\ar{r}
		& \overline{W}
	\end{tikzcd}\]
	is $(n-1)$-connected.
	
	In particular, if~$V$ has $G$-cocompact $n$-skeleton and~$\overline{Y}$ has $K$-cocompact $n$-skeleton, then~$\overline{W}$ has $G$-cocompact $n$-skeleton.
	Moreover, if~$V$ is $G$-free, then~$\overline{W}$ is $G$-free.
	\begin{proof}
		By construction of~$V$, we have a $G$-pushout of the form
		\begin{equation}
		\label{eqn:surgery_deleting}
		\begin{tikzcd}
			 \ind_\alpha Y^{(n-1)}\ar[hook]{r}\ar[hook]{d}
			& V\ar{d}
			\\
			\ind_\alpha Y^{(n)}\ar{r}
			& W^{(n)}
		\end{tikzcd}
		\end{equation}
		Since~$V^{(n-1)}=W^{(n-1)}$ and~$W$ is $(n-2)$-connected, also~$V$ is $(n-2)$-connected.
		Hence, since the $G$-CW-complex~$\ind_\varphi \overline{Y}^{(n-1)}$ is free, there exists a $G$-map
		\[
			f\colon \ind_\varphi \overline{Y}^{(n-1)}\to V
		\]
		making the following diagram commutative
		\[\begin{tikzcd}
			\ind_\varphi \ind_\beta Y^{(n-1)}\ar[hook]{r}\ar{d}{\cong}
			& \ind_\varphi \overline{Y}^{(n-1)}\ar[dashed]{d}{f}
			\\
			\ind_\alpha Y^{(n-1)}\ar[hook]{r}
			& V
		\end{tikzcd}\]
		Let~$\overline{W}$ be the $G$-CW-complex obtained as the following $G$-pushout
		\[\begin{tikzcd}
			\ind_\varphi \overline{Y}^{(n-1)}\ar[hook]{r}\ar{d}{f}
			& \ind_\varphi \overline{Y}\ar{d}
			\\
			V\ar{r}
			& \overline{W}
		\end{tikzcd}\]
		We have a commutative diagram of spaces
		\begin{equation}
		\label{eqn:surgery_factoring}
		\begin{tikzcd}
			& \ind_\beta Y^{(n-1)}\ar[hook]{r}\ar{d}
			& \overline{Y}^{(n-1)}\ar[hook]{r}\ar{d}
			& \overline{Y}\ar{d}
			\\
			& \ind_\varphi \ind_\beta Y^{(n-1)}\ar[hook]{r}\ar{d}{\cong}
			& \ind_\varphi \overline{Y}^{(n-1)}\ar[hook]{r}\ar{d}{f}
			& \ind_\varphi \overline{Y}\ar{d}
			\\
			Y^{(n-1)}\ar[hook]{r}\ar[hook,bend left]{uur}
			& \ind_\alpha Y^{(n-1)}\ar[hook]{r}
			& V\ar{r}
			& \overline{W}
		\end{tikzcd}
		\end{equation}
		The map~$Y^{(n-1)}\to \ind_\alpha Y^{(n-1)}$ is injective because the group homomorphism~$\alpha$ is injective.
		We verify that~$\overline{W}$ is $(n-1)$-connected, distinguishing between the following cases:
				
		\underline{$n=1$}:
		A CW-complex is connected if and only if its $1$-skeleton is connected.
		Therefore, to show that~$\overline{W}$ is connected, it suffices to show that any two vertices of~$\overline{W}$ are connected by an edge path in~$\overline{W}$.
		Let~$w_1,w_2\in \overline{W}^{(0)}$.
		Since~$\overline{W}^{(0)}=W^{(0)}$ and~$W$ is connected, there exists an edge path~$p$ in~$W$ from~$w_1$ to~$w_2$.
		The edges of~$p$ that lie in~$W\setminus \ind_\alpha Y$, also lie in~$\overline{W}$.
		For an edge~$e$ of~$p$ that lies in~$\ind_\alpha Y$, by translating with an element of~$G$, we may assume that~$e$ lies in the component~$Y$ of~$\ind_\alpha Y$.
		We can also consider~$Y$ as a component of~$\ind_\beta Y\subset \overline{Y}$.
		Since~$\overline{Y}$ is connected, we can connect the endpoints of~$e$ by an edge path~$q_e$ in~$\overline Y$.
		Then we replace the edge~$e$ in~$p$ by the image of~$q_e$ under the map~$\overline{Y}\to \ind_\varphi \overline{Y}$.
		By replacing in this way all edges of~$p$ that lie in~$\ind_\alpha Y$, we obtain an edge path in~$\overline{W}$ connecting~$w_1$ and~$w_2$.
		Hence~$\overline{W}$ is connected.
		
		\underline{$n=2$}:
		Since~$W$ is $1$-connected, the Seifert--van Kampen theorem applied to the pushout~\eqref{eqn:surgery_deleting} yields that~$\pi_1(V)$ is normally generated by the attaching maps of the $2$-cells of~$\ind_\alpha Y$.
		Since~$\overline{W}$ is obtained by attaching cells of dimension~$\ge 2$ to~$V$, the induced map
		\[
			\pi_1(V)\to \pi_1(\overline{W})
		\]
		is surjective.
		Together, $\pi_1(\overline{W})$ is normally generated by the attaching maps of the $2$-cells of~$\ind_\alpha Y$.
		Thus it suffices to show that the attaching maps of $2$-cells of~$\ind_\alpha Y$ are nullhomotopic in~$\overline{W}$.
		These attaching maps are the $G$-translates of the attaching maps of the $2$-cells of~$Y$.
		It suffices to show that the latter are nullhomotopic in~$\overline{W}$.
		This holds because the inclusion~$Y^{(1)}\to \overline{W}$ factors through~$\overline{Y}$, which is $1$-connected, as witnessed by the diagram~\eqref{eqn:surgery_factoring}.
		Hence~$\overline{W}$ is $1$-connected.
		
		\underline{$n\ge 3$}:
		Since~$\overline{W}^{(n-1)}=W^{(n-1)}$ and~$W$ is $(n-2)$-connected, also~$\overline{W}$ is \mbox{$(n-2)$}-connected.
		By the Hurewicz theorem, it remains to show that~$H_{n-1}(\overline{W})=0$.
		Here~$H_{n-1}(-)$ denotes homology with integer coefficients.
		We claim that the inclusions
		\[
			\ind_\alpha Y^{(n-1)}\to V\to \overline{W}
		\]
		induce surjective maps in~$H_{n-1}(-)$.
		Indeed, since~$H_{n-1}(W^{(n)})=0$, the Mayer--Vietoris sequence applied to the pushout~\eqref{eqn:surgery_deleting} yields that the induced map
		\[
			H_{n-1}(\ind_\alpha Y^{(n-1)})\to H_{n-1}(V)
		\]
		is surjective.
		Since~$\overline{W}$ is obtained by attaching cells of dimension~$\ge n$ to~$V$, the induced map
		\[
			H_{n-1}(V)\to H_{n-1}(\overline{W})
		\]
		is surjective.
		Together, the composition
		\[
			H_{n-1}(\ind_\alpha Y^{(n-1)})\to H_{n-1}(V)\to H_{n-1}(\overline{W})
		\]
		is surjective.
		Thus it suffices to show that this composition is the zero map.
		Since the group homomorphism~$\alpha\colon H\to G$ is injective, 
		the induction functor~$\IZ G\otimes_\alpha (-)$ from the category of $\IZ H$-modules to the category of $\IZ G$-modules is exact and
		we have an isomorphism of $\IZ G$-modules
		\[
			H_{n-1}(\ind_\alpha Y^{(n-1)})\cong \IZ G\otimes_\alpha H_{n-1}(Y^{(n-1)}).
		\]
		It suffices to show that the map of $\IZ$-modules
		\[
			H_{n-1}(Y^{(n-1)})\to H_{n-1}(\overline{W})
		\]
		is the zero map.
		This holds because the map factors through~$H_{n-1}(\overline{Y})=0$, as witnessed by the diagram~\eqref{eqn:surgery_factoring}.
		Hence~$\overline{W}$ is $(n-1)$-connected.
		
		This finishes the proof.
	\end{proof}
\end{lem}

\begin{proof}[Proof of Theorem~\ref{thm:combination}]
	For every~$i\in \IN$, let~$\Sigma_i$ be a set of $G$-orbit representatives of all $i$-cells of~$X$.
	For every~$\sigma\in \Sigma_i$, let~$Y_\sigma$ be a $G_\sigma$-CW-model for~$E(G_\sigma)$ with cocompact $(n-i)$-skeleton if~$i\in \{1,\ldots,n-1\}$, with cocompact $(n-1)$-skeleton if~$i=0$, and arbitrary if~$i\ge n$.
	Such models exist by assumptions~(iii) and~(iv).
	Let~$W\to X$ be the blow-up with respect to the~$(Y_\sigma)_\sigma$ (Theorem~\ref{thm:blow-up}).
	Then~$W$ is a free $G$-CW-complex that is (non-equivariantly) homotopy equivalent to~$X$.
	In particular, since~$X$ is $(n-1)$-connected by assumption~(i), also~$W$ is $(n-1)$-connected.
	
	For every~$v\in \Sigma_0$, the inclusion~$\alpha_v\colon G_v\to G$ factors through a group~$K_v$ of type~$\sfF_n$ as a composition~$\varphi_v\circ \beta_v$ by assumption~(iv).
	By Lemma~\ref{lem:cylinder}, there exists a model~$\overline{Y_v}$ for~$E(K_v)$ with cocompact $n$-skeleton containing~$\ind_{\beta_v} Y_v^{(n-1)}$ as a $K_v$-subcomplex.
	By construction, the $G$-CW-complex~$W$ contains $\coprod_{v\in \Sigma_0} \ind_{\alpha_v} Y_v$ as a $G$-subcomplex.
	Moreover, $W$ has cocompact $(n-1)$-skeleton and contains only finitely many $G$-orbits of $n$-cells outside of~$\coprod_{v\in \Sigma_0} \ind_{\alpha_v} Y_v$, using assumption~(ii).
	Since the set~$\Sigma_0$ is finite, by applying Lemma~\ref{lem:surgery} inductively, we obtain a $G$-CW-complex~$\overline{W}$ that is free, $(n-1)$-connected, and has cocompact $n$-skeleton.
	Hence~$G$ is of type~$\sfF_n$.
\end{proof}

We obtain the following consequences for group extensions and amalgamated products.

\begin{proof}[Proof of Corollary~\ref{cor:extension}]
	Let~$Z$ be a $Q$-CW-model for~$EQ$ with cocompact $n$-skeleton.
	Apply Theorem~\ref{thm:combination} to the $G$-CW-complex~$X\coloneqq \res_{G\to Q}Z$ whose cell stabilisers are~$N$.
\end{proof}

As a special case of Corollary~\ref{cor:extension}, we recover the following result by Kuckuck.

\begin{cor}[{\cite[Proposition~4.3]{Kuckuck14}}]
\label{cor:two_extensions}
	Let~$n\in \IN_{\ge 1}$.
	Let the following be a commutative diagram of groups, where the rows are group extensions:
	\[\begin{tikzcd}
		1\ar{r} & N\ar{r}\ar{d}{=} & G'\ar{r}\ar{d} & Q'\ar{r}\ar{d} & 1
		\\
		1\ar{r} & N\ar{r} & G\ar{r} & Q\ar{r} & 1
	\end{tikzcd}\]
	If~$N$ is of type~$\sfF_{n-1}$ and~$Q$ and~$G'$ are of type~$\sfF_n$, then~$G$ is of type~$\sfF_n$.
\end{cor}

\begin{proof}[Proof of Corollary~\ref{cor:amalgam}]
	Apply Theorem~\ref{thm:combination} to the Bass--Serre tree~$X$ associated to the amalgamated product~$G=G_1\ast_{G_0} G_2$ whose vertex stabilisers are conjugates of~$G_1$ and~$G_2$ and whose edge stabilisers are conjugates of~$G_0$.
\end{proof}

\begin{cor}
\label{cor:two_amalgams}
	Let~$n\in \IN_{\ge 1}$.
	Let~$G=G_1\ast_{G_0} G_2$ be an amalgamated product, where~$G_0,G_1,G_2$ are of type~$\sfF_{n-1}$.
	If there exists a subgroup~$G_0'$ of~$G_0$ such that~$G_1\ast_{G_0'} G_2$ is of type~$\sfF_n$, then~$G$ is of type~$\sfF_n$.
	\begin{proof}
		This follows from Corollary~\ref{cor:amalgam} because for~$j\in \{1,2\}$, the inclusion~$G_j\to G$ factors through~$G_1\ast_{G_0'} G_2$.
	\end{proof}
\end{cor}

\section{Examples}
\label{sec:examples}

We give examples where Corollary~\ref{cor:extension} and Corollary~\ref{cor:amalgam} apply but the classical Corollary~\ref{cor:extension_classical} and Corollary~\ref{cor:amalgam_classical} do not.
This requires groups that are of type~$\sfF_{n-1}$ but not of type~$\sfF_n$.
A rich supply of such groups is given by Bestvina--Brady groups.

Let~$L$ be a finite flag simplicial complex.
The \emph{right-angled Artin group~$A_L$} has generators corresponding to the vertices of~$L$ subject to the relation that two generators commute if the corresponding vertices span an edge in~$L$.
Right-angled Artin groups admit a finite model for~$B(A_L)$, the Salvetti complex, and hence are of type~$\sfF_n$ for every~$n\in \IN$.
Consider the group homomorphism
\begin{equation}
\label{eqn:BB}
	\varphi\colon A_L\to \IZ
\end{equation}
that sends every standard generator of~$A_L$ to~$1\in \IZ$.
The \emph{Bestvina--Brady group~$H_L$} is defined as the kernel~$\ker(\varphi)$.

\begin{thm}[{\cite{Bestvina-Brady97}}]
\label{thm:Bestvina-Brady}
	Let~$n\in \IN_{\ge 1}$ and let~$L$ be a finite flag simplicial complex.
	Then the group~$H_L$ is of type~$\sfF_n$ if and only if~$L$ is $(n-1)$-connected.
\end{thm}

In particular, if~$L$ is $(n-2)$-connected but not $(n-1)$-connected, then~$H_L$ is of type~$\sfF_{n-1}$ but not of type~$\sfF_n$.
By convention, a space is~$(-1)$-connected if and only if it is non-empty.
Example~\ref{ex:extension} is inspired by~\cite[Corollary~4.6]{Kuckuck14}.

\begin{ex}
\label{ex:extension}
	Let~$n\in \IN_{\ge 1}$.
	Let~$L$ be a finite flag simplicial complex that is $(n-2)$-connected but not $(n-1)$-connected.
	Let~$A_L$ and~$H_L$ be the associated right-angled Artin group and Bestvina--Brady group, respectively, and let~$\varphi\colon A_L\to \IZ$ be the group homomorphism~\eqref{eqn:BB}.
	Let~$Q$ be a group of type~$\sfF_n$ and let~$\mu\colon Q\to \IZ$ be an epimorphism.
	Let~$P\coloneqq A_L\times_\IZ Q$ be the pullback with respect to~$\varphi$ and~$\mu$ which fits into a short exact sequence of the form
	\begin{equation}
	\label{eqn:extension}
		1\to H_L\to P\to Q\to 1.
	\end{equation}
	Since the group~$\IZ$ is free, there exists a right-inverse~$\nu$ of~$\mu$.
	Then the group homomorphism~$\widetilde{\nu}\colon A_L\to P$ given by
	\[
		\widetilde{\nu}(a)\coloneqq \bigl(a,\nu\circ \varphi(a)\bigr)
	\]
	for~$a\in A_L$ is well-defined.
	Note that~$\widetilde{\nu}$ restricted to~$H_L$ is the inclusion~$H_L\to P$.
	In other words, the inclusion~$H_L\to P$ factors through~$A_L$ which is of type~$\sfF_n$.
	Hence Corollary~\ref{cor:extension} applies  to the extension~\eqref{eqn:extension} and yields that~$P$ is of type~$\sfF_n$.
	On the other hand, the classical Corollary~\ref{cor:extension_classical} does not apply to the extension~\eqref{eqn:extension} because~$H_L$ is not of type~$\sfF_n$.
\end{ex}

\begin{ex}
\label{ex:amalgam}
	Let~$n\in \IN_{\ge 1}$.
	Let~$L$ be a finite flag simplicial complex that is $(n-2)$-connected and not $(n-1)$-connected.
	Let~$A_L$ and~$H_L$ be the associated right-angled Artin group and Bestvina--Brady group, respectively.
	By~\cite[Example~2.1]{Haglund-Wise21}, the group~$A_L\ast \IZ$ splits as an amalgamated product
	\[\begin{tikzcd}
		H_L\ast H_L\ar[hook]{r}{\mu}\ar[hook,swap]{d}{\nu}
		& H_L\ast \IZ\ar{d}
		\\
		H_L\ast \IZ\ar{r}
		& A_L\ast \IZ
	\end{tikzcd}\]
	Indeed, the group~$A_L\ast \IZ$ is the fundamental group of a theta-graph with two vertex groups equal to~$H_L$ and the three edge groups~$H_L$, $H_L$, and~$\{1\}$ with suitable inclusions into the vertex groups.
	Viewing the theta-graph as the union of two circles sharing the edge with trivial edge group yields the above splitting.
	Note that~$A_L\ast \IZ$ is of type~$\sfF_n$ by Corollary~\ref{cor:amalgam_classical}.
	Similarly~$H_L\ast \IZ$ is of type~$\sfF_{n-1}$, but not of type~$\sfF_n$ because finiteness properties pass to retracts~\cite{Alonso94}.

	Let~$C$ be a group of type~$\sfF_{n-1}$ that fits into a commutative diagram of monomorphisms
	\[\begin{tikzcd}
		& H_L\ast H_L\ar[dashed,hook]{d}\ar[hook]{dr}{\mu}\ar[hook,swap]{dl}{\nu}
		\\
		H_L\ast \IZ
		& C\ar[dashed,hook]{r}{\widetilde{\mu}}\ar[dashed,hook,swap]{l}{\widetilde{\nu}}
		& H_L\ast \IZ
	\end{tikzcd}\]
	(For example, one can take~$C$ to be a free product of~$k$ copies of~$H_L$ for~$k\ge 3$.)
	Then Corollary~\ref{cor:two_amalgams} applies and yields that the amalgamated product
	\begin{equation}
	\label{eqn:amalgam}
	\begin{tikzcd}
		C\ar[hook]{r}{\widetilde{\mu}}\ar[hook,swap]{d}{\widetilde{\nu}}
		& H_L\ast \IZ\ar{d}
		\\
		H_L\ast \IZ\ar{r}
		& (H_L\ast \IZ)\ast_C (H_L\ast \IZ)
	\end{tikzcd}
	\end{equation}
	is of type~$\sfF_n$.
	On the other hand, the classical Corollary~\ref{cor:amalgam_classical} does not apply to the amalgamated product~\eqref{eqn:amalgam} because~$H_L\ast \IZ$ is not of type~$\sfF_n$.
	
	Moreover, it follows from~\cite[Theorem~1.2]{Haglund-Wise21} that~$C$ is not of type~$\sfF_n$.
\end{ex}

Lastly, we note that Corollary~\ref{cor:amalgam_classical} cannot be improved by relaxing the condition on~$G_0$ in a similar way to Corollary~\ref{cor:amalgam}.

\begin{ex}
\label{ex:edges}
	Let~$n\in \IN_{\ge 2}$.
	Let~$G=G_1\ast_{G_0} G_2$ be an amalgamated product.
	If~$G_1$ and~$G_2$ are of type~$\sfF_n$ and~$G_0$ is of type~$\sfF_{n-2}$, then~$G$ need not be of type~$\sfF_n$.
	Clearly, the inclusion~$G_0\to G$ factors through~$G_1$ and~$G_2$.
	
	Indeed, let~$L=\Sigma^{n-1} S^0 = L_1\cup_{L_0} L_2$ for~$L_1=L_2=C\Sigma^{n-2}S^0$ and~$L_0=\Sigma^{n-2} S^0$, where~$\Sigma(-)$ and~$C(-)$ denote the suspension and cone, respectively.
	Let~$H_L$ and~$H_{L_j}$ for~$j\in \{0,1,2\}$ be the associated Bestvina--Brady groups.
	Since~$L_0$ is non-empty, the group~$H_L$ splits as an amalgamated product~\cite[Section~III]{Droms87}
	\[
		H_L\cong H_{L_1}\ast_{H_{L_0}} H_{L_2}.
	\]
	Since~$L_1$ and~$L_2$ are contractible, $L_0\simeq S^{n-2}$, and~$L\simeq S^{n-1}$, it follows from Theorem~\ref{thm:Bestvina-Brady} that the groups~$H_{L_1}$ and~$H_{L_2}$ are of type~$\sfF_n$, the group~$H_{L_0}$ is of type~$\sfF_{n-2}$, and the group~$H_L$ is not of type~$\sfF_n$.
\end{ex}

\bibliographystyle{alpha}
\bibliography{bib}

\setlength{\parindent}{0cm}

\end{document}